\documentclass[11pt,a4paper]{article}
\usepackage[T1]{fontenc}
\usepackage{lmodern}
\usepackage[margin=29mm,top=27mm,bottom=28mm]{geometry}
\usepackage{amsmath,amssymb,amsthm,microtype}
\usepackage[hidelinks,bookmarksnumbered=true,
  pdftitle={A Proof of the Resistance Spectrum Conjecture for Complete Bipartite Graphs},
  pdfauthor={Guangfu Wang},
  pdfkeywords={Effective resistance, resistance spectrum, complete bipartite graph, graph recognition}]{hyperref}
\newtheorem{theorem}{Theorem}[section]
\newtheorem{lemma}[theorem]{Lemma}
\newcommand{\RS}{\operatorname{RS}}
\newcommand{\eps}{\varepsilon}
\newcommand{\tr}{\operatorname{tr}}
\newcommand{\one}{\mathbf{1}}
\newcommand{\doi}[1]{\href{https://doi.org/#1}{\mbox{\texttt{doi:\,#1}}}}
\begin{document}
\begin{center}
{\LARGE\bfseries A Proof of the Resistance Spectrum Conjecture\\[3pt]
for Complete Bipartite Graphs\par}
\vspace{12pt}
{\large Guangfu Wang\par}
\vspace{4pt}
{\small School of Mathematics and Information Sciences, Yantai University,\\
Yantai, Shandong Province 264005, China\\[2pt]
Correspondence\quad\href{mailto:gfwang@ytu.edu.cn}{\texttt{gfwang@ytu.edu.cn}}\par}
\end{center}
\begin{abstract}
The resistance spectrum of a connected graph is the multiset of effective resistances between unordered pairs of distinct vertices when each edge has unit resistance. Liu, Pan, Jin and Li conjectured that every complete bipartite graph is uniquely determined by its resistance spectrum among all connected simple graphs. We prove this conjecture. The main ingredients are local identities for effective resistances, a minimum-degree rigidity lemma, an analysis of vertices meeting both extremal resistance values, and a spectral obstruction for the adjacency matrix of an induced regular subgraph. The argument covers all parameter pairs left open by the known results and requires no computational verification.
\end{abstract}


\section{Introduction}
All graphs are finite, simple, undirected and connected unless otherwise stated. Give every edge unit resistance. For vertices $x,y$ in a graph $G$, write $R_{xy}=R_G(x,y)$ for their effective resistance, also known as resistance distance \cite{KR}. The resistance spectrum is the multiset
\[
 \RS(G)=\bigl\{\!\bigl\{R_{xy}:\{x,y\}\in\tbinom{V(G)}2\bigr\}\!\bigr\}.
\]
Here spectrum refers to the multiset of entries above the diagonal of the resistance matrix, not its eigenvalue spectrum. A graph $G$ is determined by its resistance spectrum if $\RS(H)=\RS(G)$ implies $H\cong G$ for any connected simple graph $H$.

The full labeled resistance matrix determines the underlying graph by double centering. In contrast, Xu, Zhou and Pan \cite{XZP} constructed arbitrarily large families of nonisomorphic graphs sharing a resistance spectrum. Positive results for specific graph families were obtained by Xing et al.~\cite{Xing}, Diao et al.~\cite{Diao}, Sardar and Bu \cite{SB}, and Li et al.~\cite{LPL}.

For $m\le n$, Liu, Pan, Jin and Li \cite[Theorems 3.1--3.4]{Liu} proved determination of $K_{m,n}$ by its resistance spectrum when $m=n$, $n=m+1$, $m=2$, or $n>3m+1$. They conjectured that the same holds without these restrictions \cite[Conjecture 4.1]{Liu}. Our main result settles this conjecture.

\begin{theorem}\label{main}
For all positive integers $m,n$, every connected simple graph $G$ satisfying
\[
 \RS(G)=\RS(K_{m,n})
\]
is isomorphic to $K_{m,n}$.
\end{theorem}

The order of $G$ is determined by the cardinality of the multiset, and equals $m+n$. For $2\le m\le n-2$ the three distinct resistance values of the target are
\begin{equation}\label{support}
 \frac2n,\qquad \frac{m+n-1}{mn},\qquad \frac2m,
\end{equation}
with multiplicities $\binom m2$, $mn$ and $\binom n2$, respectively \cite{Gervacio}. The comparison graph is not assumed to be bipartite.

The proof proceeds as follows. We first establish a sharp minimum-degree bound and show that equality forces the target graph. In a counterexample, a vertex must occur in pairs of both extremal resistance values. We analyze small differences between the sizes of the two parts and exclude true twins among such vertices. The remaining structure gives an induced regular subgraph whose adjacency eigenvalues violate a spectral criterion derived from the resistance matrix. This last obstruction completes the proof.

\section{Preliminaries}\label{basic}
Write $N(x)$ for the neighborhood of $x$, $d_x=|N(x)|$, and $\eps_{xy}$ for the indicator of adjacency. We use $\one$ for an all-ones vector and $J$ for an all-ones matrix of the indicated size. Let $L$ be the Laplacian and $L^+$ its Moore--Penrose inverse. For a scale $\rho>0$, write $W_{xy}=\rho R_{xy}$, with $W_{xx}=0$, and put
\[
 \gamma=2\rho,\qquad f_x=\gamma-\sum_{z\in N(x)}W_{xz}.
\]
The local resistance identity \cite{Chen} and Foster's identity \cite{Foster} give
\begin{align}
 f_x&=\sum_{z\in N(x)}(W_{xy}-W_{zy})\quad(x\ne y),\label{local}\\
 \gamma&=\sum_{z\in N(x)}(W_{xy}+W_{xz}-W_{zy})\quad(x\ne y),\label{sum}\\
 \sum_{xy\in E(G)}W_{xy}&=\rho(N-1).\label{foster}
\end{align}
Indeed, the unit-current equation gives
$W_{xy}=\rho(e_x-e_y)^{\mathsf T}L^+(e_x-e_y)$.
Writing $\Pi=I-J/N$, we have $\Pi W\Pi=-\gamma L^+$, which recovers $L$ and hence the labeled graph \cite{Bapat}. Since $LL^+=\Pi$,
\begin{equation}\label{LW}
 LW+\gamma I=f\one^{\mathsf T}.
\end{equation}
Conversely, a symmetric hollow matrix satisfying \eqref{LW} for some $f$ is the scaled resistance matrix. Indeed, multiplying on the left by $L^+$ and on the right by $\Pi$ recovers its double centering, which determines each entry by testing on $e_x-e_y$. Equations \eqref{local} and \eqref{sum} are the off-diagonal form of \eqref{LW}. Summing the unit-current formula over the edges gives \eqref{foster} by $\tr(LL^+)=N-1$.
We shall use the bound
\begin{equation}\label{deg}
 R_G(x,y)\ge\frac4{d_x+d_y+2\eps_{xy}}.
\end{equation}
Indeed, for $b=e_x-e_y$ we have $b\perp\one$ and
$4=(b^{\mathsf T}b)^2\le (b^{\mathsf T}Lb)(b^{\mathsf T}L^+b)$ by Cauchy--Schwarz. Equality holds precisely when $b$ is an eigenvector of $L$, equivalently when $x$ and $y$ have the same neighbors outside $\{x,y\}$. We call such vertices \emph{true twins} if adjacent and \emph{false twins} otherwise. Their transposition is an automorphism and preserves all resistances.

For $m=1$, every resistance of the star is at least one and at most two. If a connected graph has the same resistance spectrum, it has no cycle: an edge on a cycle has resistance strictly less than one by the parallel law (or Rayleigh monotonicity). The graph is therefore a tree, in which resistance equals graph distance. Its diameter is at most two, so its order identifies it as $K_{1,n}$. The known results of Liu et al.~\cite[Theorems 3.1--3.4]{Liu} settle the cases $m=n$, $n=m+1$, $m=2$, and $n>3m+1$. Thus it suffices to prove Theorem~\ref{main} for $3\le m\le n-2$ and $n\le3m+1$.

\section{Three values and a sharp minimum degree bound}\label{sec:min}
For the remainder of the proof of Theorem~\ref{main}, assume that $3\le m\le n-2$, $n\le3m+1$, $N=m+n$, and $\RS(G)=\RS(K_{m,n})$. Thus $G$ has order $N$ and precisely the values in \eqref{support}. Set
\[
 \rho=mn,\quad A=2m,\quad B=N-1,\quad C=2n,\quad \gamma=mC=2mn.
\]
The off-diagonal entries of $W$ are $A<B<C$. We put
\[
 k=n-m\ge2,\qquad t=B-A=k-1,\qquad u=C-B=k+1.
\]
For $D\in\{A,B,C\}$, a $D$-pair is a pair $\{x,y\}$ with $W_{xy}=D$. We refer to such pairs as $D$-edges or $D$-nonedges according to adjacency in $G$. Write $D_x=\{y:W_{xy}=D\}$, and call its members the $D$-partners of $x$. An $A$-free vertex has $A_x=\varnothing$, and similarly for $C$. A vertex is \emph{mixed} if it has both an $A$-partner and a $C$-partner. Expanding \eqref{local} gives
\begin{equation}\label{rows}
 f_x=\begin{cases}
 A\eps_{xy}-t|N(x)\cap B_y|-(t+u)|N(x)\cap C_y|,&W_{xy}=A,\\
 B\eps_{xy}+t|N(x)\cap A_y|-u|N(x)\cap C_y|,&W_{xy}=B,\\
 C\eps_{xy}+u|N(x)\cap B_y|+(t+u)|N(x)\cap A_y|,&W_{xy}=C.
 \end{cases}
\end{equation}
In particular, an $A$-partner forces $f_x\le A$, a $C$-partner forces $f_x\ge0$, and a $C$-edge forces $f_x\ge C$. No endpoint of an $A$-pair is incident with a $C$-edge. If $f_x>B$, every $A$-free vertex different from $x$ has value $C$ to $x$. A $B$-edge to a $C$-free vertex forces $f_x\ge B$.

We first bound the minimum degree. In the equality case a double count and a harmonic extension recover the two parts.

\begin{lemma}\label{lem:minimum-degree}
The minimum degree of $G$ is at least $m$. If $G$ has a vertex of degree $m$, then $G\cong K_{m,n}$.
\end{lemma}
\begin{proof}
We first show that any vertex $x$ of degree less than $m$ must form a
$C$-pair with every other vertex. If $W_{xy}=A$, each summand in
\eqref{sum} is at most $C$ except possibly the term with $z=y$, which
equals $2A$. Hence
\[
  mC=2mn\le d_x C+A,
\]
and $A<C$ gives $d_x\ge m$. Suppose instead that $x$ has no $A$-partner
but $W_{xy}=B$. For $z\in N(x)\setminus\{y\}$, the summand in
\eqref{sum} is at most $2B-A=C-2$ if $W_{xz}=B$. If $W_{xz}=C$, then
$z$ is an endpoint of a $C$-edge and has no $A$-partner, so the summand
is at most $B+C-B=C$. The possible term with $z=y$ is $2B=C+A-2$.
Again $mC\le d_x C+A$ and $d_x\ge m$.

\medskip
\noindent\textit{Excluding a vertex of degree less than $m$.}
Suppose that $d_i<m$. Since every pair containing $i$ is a $C$-pair,
\eqref{local} applied with second vertex $i$ gives
\[
 f_x=\begin{cases}
 C & \text{if }x\in S,\\
 0 & \text{if }x\in X,
 \end{cases}
 \qquad S=N(i),\qquad X=V(G)\setminus(S\cup\{i\}).
\]
Every $s\in S$ is $A$-free and satisfies $f_s=C>B$. By \eqref{rows}, all pairs in $S$ have value $C$. For any $s\in S$, using $s$ as the second
vertex in \eqref{local} gives $f_i=C$. On the other hand
$f_i=(m-d_i)C$. Thus $d_i=m-1$ and $|X|=n$.

For $x\in X$, put $T_x=\{s\in S:W_{xs}=B\}$. Since $S$ has no
vertex with an $A$-partner, \eqref{local} at $i$ with second vertex $x$
gives
\[
 C=f_i=\sum_{s\in S}(C-W_{sx})=u|T_x|.
\]
In particular every $T_x$ has the same size $h=C/u>1$.
For $s\in S\setminus T_x$ we have $W_{xs}=C$, so
\[
 0=f_x=\sum_{z\in N(x)}(C-W_{zs}).
\]
All summands are nonnegative. Consequently $N(x)\cap S\subseteq T_x$
and $T_z\subseteq T_x$ for every $z\in N(x)\cap X$.
Equality of their sizes shows that $T_x$ is constant on each connected
component of $G[X]$.

If $x$ has a neighbor $r\in S$, then $N(x)\cap S=T_x$.
Indeed, for a nonneighbor $s\in T_x$ all terms of
$0=f_x=\sum_{z\in N(x)}(B-W_{zs})$ would be nonpositive and the term
with $z=r$ would be strictly negative.

We next show that every $x\in X$ has a neighbor in $S$. Let $D$ be
the component of $G[X]$ containing $x$. The function $z\mapsto W_{zx}$
is harmonic at each vertex of $D\setminus\{x\}$ by \eqref{local}
and $f_z=0$. Its value is zero at $x$ and is $B$ at each vertex of
$S$ adjacent to $D$, since all such vertices belong to $T_x$.
Hence $W_{zx}<B$ for every $z\in D\setminus\{x\}$. Indeed, a maximum
on $D$ of at least $B$ would propagate along a path in $D$ to $x$ by
the averaging identity. It follows that all these values equal $A$.
If $x$ had no neighbor in $S$, we would obtain
$0=f_x=2mn-d_x A$, giving $d_x=n>|X|-1$, a contradiction.

Thus every vertex of a component $D$ of $G[X]$ has the same neighborhood $T$ outside $D$. Let $D'$ be a different component with associated set $T'$. Fix $x'\in D'$ and put $r=(W_{zx'})_{z\in D}$. If $L_D$ denotes the Laplacian of the subgraph induced by $D$, then \eqref{local} gives
\[
 (L_D+hI)r=\left(\sum_{s\in T}W_{sx'}\right)\one .
\]
Since $L_D$ is positive semidefinite and $h>0$, the solution is unique. Using $L_D\one=0$ we obtain
\[
 W_{zx'}=\frac{1}{h}\sum_{s\in T}W_{sx'}
 =C-\frac{u}{h}|T\cap T'|\qquad(z\in D).
\]
This value belongs to $[B,C]$, so it is either $B$ or $C$. Thus the distinct sets among the $T_x$ are pairwise disjoint.

For any such set $T$ choose distinct $r,s\in T$. Each $x$ with
$T_x=T$ is adjacent to $r$ and satisfies $W_{xs}=B$. Therefore
\[
 C=f_r=\sum_{z\in N(r)}(C-W_{zs})
 \ge u\,|\{x\in X:T_x=T\}|.
\]
There are at most $h=|T|$ vertices of $X$ with each given set $T$.
Disjointness now yields $n=|X|\le |S|=m-1$, a contradiction.

\medskip
\noindent\textit{A vertex of degree $m$.}
Let $d_i=m$. If $i$ has an $A$-partner, then $f_i\le A$ by
\eqref{local}, so $i$ has no incident $C$-edge. This gives
$f_i\ge m(C-B)=mu>A$, a contradiction. Set
\[
 P=\{x\in N(i):W_{ix}=B\},\qquad Q=N(i)\setminus P,
 \qquad p=|P|,\qquad q=|Q|.
\]
Thus $p+q=m$ and $f_i=pu$. We have $p>0$, since otherwise
$f_i=0$ while $i$ is an endpoint of a $C$-edge. Every $B$-partner of
$i$ is adjacent to $i$. In fact a nonadjacent $B$-partner would give
$mC\le p(C-2)+qC<mC$ by the estimates at the start of the proof.

Let $e$ be the number of $C$-pairs with one endpoint in $P$ and the
other in $Q$. For $y\in Q$ there are no $A$-pairs containing $y$, so
\eqref{local} gives
\[
 pu=f_i=C+u\,|\{z\in N(i)\setminus\{y\}:W_{yz}=B\}|.
\]
At least $C/u$ vertices of $P$ therefore form $C$-pairs with $y$,
and $ue\ge qC$. In the other direction, for $x\in P$ put
$e_x=|\{y\in Q:W_{xy}=C\}|$. Applying \eqref{sum} with first vertex
$i$ and second vertex $x$ gives
\[
 mC\le 2B+(p-1)(C-2)+qC-u e_x=mC+2q-u e_x.
\]
Here each vertex of $Q$ contributes at most $C$, with a loss of $u$
for each $C$-pair counted by $e_x$. Summing gives
$qC\le ue\le 2pq$. Since $C=2n>2p$, we have $q=0$.

It follows that $P=N(i)$ has size $m$, and equality holds for every $x\in P$. This forces $W_{xz}=A$ for all distinct $x,z\in P$. To recover the cross-pairs, let $F=V(G)\setminus P$ and write $g_y=|N(y)\cap P|$ for $y\in F$. For $y\in F\setminus\{i\}$ we have $W_{iy}=C$. Using \eqref{local} in both orders gives
\begin{equation}\label{pin}
 \sum_{p\in P}W_{py}=mB,\qquad f_y=u g_y.
\end{equation}
These equalities also hold at $i$ directly. If $g_y>0$, a $C$-partner $p\in P$ would be nonadjacent to $y$, since $p$ has an $A$-partner. This would give $f_y\ge(t+u)g_y$ by the last line of \eqref{rows}, since all other members of $P$ are $A$-partners of $p$. Thus every term in the first sum is at most $B$, forcing equality term by term.

Fix $p\in P$. At each vertex $y\in F$ with $g_y=0$, equation \eqref{pin} gives $f_y=0$, so $W_{yp}$ is the average of $W_{zp}$ over its neighbors $z\in F$. Every component of $G[F]$ contains a vertex with a neighbor in $P$ by connectivity. Since the boundary values are all $B$, the maximum and minimum principles give $W_{yp}=B$ throughout $F$.

Now for any $y\in F\setminus\{i\}$ and $p\in P$, equation \eqref{local} gives
\[
 u g_y=f_y=A\eps_{yp}+t g_y.
\]
Thus $y$ is adjacent to all or none of $P$. A vertex adjacent to all of $P$ has $f_y=um$, and its $m$ incident $B$-edges exhaust the sum $mC-f_y=mB$. Hence it has no neighbor in $F$. This also holds for $i$. Connectivity forces every vertex of $F$ to be adjacent to all of $P$. These $mn$ edges exhaust \eqref{foster}, as required.
\end{proof}

We next show that a counterexample must have a mixed vertex.
\begin{lemma}\label{mixed}
If no vertex is mixed, then $G\cong K_{m,n}$.
\end{lemma}
\begin{proof}
Let $P$ be the set of endpoints of $A$-pairs and let $F=V(G)\setminus P$. Both $P$ and the set of endpoints of $C$-pairs are nonempty. Every $P$--$F$ pair has value $B$. For a vertex $y$ with a $C$-partner put $s=|N(y)\cap P|$. Comparing a $C$-partner with any $p\in P$ gives
\[
 us\le f_y=B\eps_{yp}+t|N(y)\cap A_p|.
\]
Some such $y$ has $s>0$. Otherwise each endpoint $y$ of a $C$-pair would have $f_y=0$, forcing every neighbor of $y$ to be a $C$-partner of the other endpoint by \eqref{rows}. This would separate the endpoints of $C$-pairs from $P$.

For this $y$, since $u>t$, every vertex of $P$ is adjacent to $y$. Each $p\in P$ has an $A$-partner, so $B<f_y\le B+t(s-1)=A+ts$. All pairs from $y$ to $F\setminus\{y\}$ must therefore have value $C$. A $C$-edge would give $f_y\ge C+us>A+ts$. Thus $d_y=s$ and $us\le mC-Bs$, whence $d_y\le m$. Lemma~\ref{lem:minimum-degree} finishes the proof.
\end{proof}
\section{Small differences and mixed true twins}\label{sec:twins}

Suppose from now on that $G$ is a counterexample. By Lemma~\ref{lem:minimum-degree},
\begin{equation}\label{mindeg}
 \delta(G)\ge m+1.
\end{equation}
We first record a restriction that will be used throughout. Every vertex $x$ with a $C$-partner $y$ satisfies $d_x\le n-1$. Indeed, $f_x\ge0$ gives $d_x\le n$. Equality would give $f_x=0$ and only $A$-edges at $x$. By \eqref{rows}, $xy$ would be a nonedge and every neighbor of $x$ would have value $C$ to $y$. None of these neighbors could be adjacent to $y$, since each has an $A$-partner. Then $d_y\le N-2-n=m-2$, a contradiction. By \eqref{deg}, any $A$-pair between vertices of degree at most $n-1$ consists of adjacent true twins of degree $n-1$.

\begin{lemma}\label{small}
There is no counterexample with $k=2$ or $k=3$.
\end{lemma}
\begin{proof}
If a vertex $x$ is $A$-free, then
\[
 f_x\le 2mn-B(m+1)=
 \begin{cases}m-1& (k=2),\\ 2m-2& (k=3).\end{cases}
\]
For each vertex $x$ with an $A$-partner, we have $f_x\le A$. Hence all vertices satisfy $f_x<B$, so there are no $C$-edges and every edge at a $C$-free vertex has value $A$.

We claim that $P=\{x:f_x\le0\}$ consists precisely of the vertices of degree at least $n$, and all of them are $C$-free. Certainly $d_x\ge n$ implies $f_x\le0$. If $x\in P$ had a $C$-partner $y$, then $f_x=0$ and $d_x\ge n-1$, since $B(n-2)<2mn$ in both cases and all edges have value at most $B$. Equation \eqref{rows} gives $W_{zy}=C$ for every neighbor $z$ of $x$. There are no $C$-edges, so $d_y\le N-2-d_x\le m-1$. This contradicts \eqref{mindeg}, so $x$ is $C$-free. All its edges then have value $A$, giving $f_x=A(n-d_x)$ and proving the claim.

Write $c_{xy}=|N(x)\cap N(y)|$. In $V(G)\setminus P$, partition the vertices by equality of their closed neighborhoods. We refer to the resulting sets, including singleton sets, as classes, and denote the size of the class of $x$ by $p_x$. The $A$-pairs with both endpoints outside $P$ are exactly the pairs in the same class. Indeed, each such $A$-pair consists of true twins of degree $n-1$. Conversely, true twins have resistance $2/(d_x+1)$ by equality in \eqref{deg}. If $d_x\le n-2$, this resistance is strictly greater than $A/(mn)$ and, in the only possible case $k=3$, $d_x=m+1$, it is strictly less than $B/(mn)$ since $m(m+3)<(m+1)(m+2)$. Thus a nonsingleton class has degree $n-1$.

\smallskip
\noindent\emph{Case 1. $P$ is empty.}
A $B$-nonedge $xy$ would have $N(x)\cap A_y=\varnothing$ by the twin property, giving $f_x\le0$. Hence between distinct classes the edges have value $B$ and the nonedges have value $C$. Also
\[
 f_x=mC-Bd_x+t(p_x-1).
\]
For a $B$-edge $xy$ we obtain
\[
 f_x=B+t(p_y-1)-u(d_x-1-c_{xy}).
\]
Subtracting the reversed equation and using the first display gives
\begin{equation}\label{classes}
 2t(p_x-p_y)=(B-u)(d_x-d_y).
\end{equation}
The relation also holds within each class, hence for all pairs by connectivity. For a $C$-pair we have $f_x=u c_{xy}=f_y$.

If $k=2$, every degree is $n-1$, so all classes have the same size $p$. As there is an $A$-pair, $p\ge2$. Both $N$ and the closed neighborhood size $n$ are divisible by $p$, giving $p=2$. Now $f_x=m$ for all $x$. A $C$-pair gives $3\mid m$, while a $B$-edge gives $3\mid B+1-m=n$, a contradiction.

If $k=3$, the vertices of degree $n-1$ have common class size $p$ with $f_x=2p-6>0$, so $p\ge4$. Such vertices exist because there is an $A$-pair. They cannot comprise the whole graph, since then $p$ would divide both $n$ and $N=2n-3$. Vertices of degree $n-2$ have singleton classes and $f_x=2m-2$. By \eqref{classes}, $4(p-1)=2m-2$, so $m=2p-1$. The two $f$-values differ. Every pair of different degrees must therefore be adjacent. Each vertex of degree $n-1$ has exactly $m$ nonneighbors, all in classes of size $p$, contrary to $m=2p-1$.

\smallskip
\noindent\emph{Case 2. $|P|\ge2$.}
Any distinct $p,q\in P$ have a common neighbor since $2n>N$. Its edges to both have value $A$. A $B$-pair $pq$ would give $f_p\ge t>0$ as $q$ is $C$-free. Hence $W_{pq}=A$ and
\[
 A(n-d_p)=A\eps_{pq}-t|N(p)\cap B_q|.
\]
Since $|B_q|\le N-1-n=m-1$ and $t(m-1)<A$, the left side is a nonpositive multiple of $A$ and the right side is greater than $-A$. Thus $d_p=n$ and $\eps_{pq}=0$. By \eqref{deg} the vertices of $P$ are pairwise false twins. Let $V$ be their common neighborhood and put $W'=V(G)\setminus(P\cup V)$.

No $A$-pair joins $V$ to $W'$, since true twins cannot differ in adjacency to $P$. All pairs from $P$ to $W'$ have value $B$ since the endpoints of an $A$-nonedge belong to $P$. For $w\in W'$ and $p\in P$,
\[
 0=f_p=\sum_{y\in V}(B-W_{yw}).
\]
Every summand is nonpositive. Thus all $V$--$W'$ pairs have value $B$. For such a nonedge $yw$, every $A$-partner of $w$ is a true twin of $w$, so $f_y\le0$, a contradiction. Hence $d_w\ge n$, also impossible. We have $W'=\varnothing$ and $|P|=m$. A $C$-pair must lie in $V$, but its endpoints have all $m$ vertices of $P$ as common $A$-neighbors. This gives $f_y\ge(t+u)m>A$, a contradiction.

\smallskip
\noindent\emph{Case 3. $P=\{i\}$.}
Set $V=N(i)$ and $W'=V(G)\setminus(V\cup\{i\})$. The pairs from $i$ to $V$ have value $A$ and those to $W'$ have value $B$. As in Case 2, no $A$-pair joins $V$ to $W'$. A $B$-nonedge from $v\in V$ to $w\in W'$ would give $f_v\le0$, since the $A$-partners of $w$ are true twins of $w$. Thus $V$--$W'$ pairs have value $B$ on edges and $C$ on nonedges.

Write $d_i=n+j$ with $j\ge0$. If $W'$ is nonempty, for any $w\in W'$ we have
\[
 -Aj=f_i=-u|V\cap C_w|.
\]
Thus $j>0$, since otherwise $d_w\ge n$. In particular $|W'|\le m-2$, a bound also valid when $W'$ is empty. For $v\in V$ put $\ell_v=|N(v)\cap W'|$ and let $b_v$ count its $B$-neighbors in $V$. Applying \eqref{local} with second vertex $i$ and comparing with the definition of $f_v$ gives
\begin{equation}\label{single}
 f_v=A-t\ell_v>t,\qquad A(n-1-d_v)=t b_v.
\end{equation}
A $B$-nonedge within $V$ gives $f_v\le t$ since only $i$ could contribute positively. It follows that all nonedges outside $\{i\}$ have value $C$ (for pairs in $W'$ use the same twin argument as in Case 1).

By \eqref{single}, each vertex of $V$ either has degree $n-1$ and $b_v=0$, or has $k=3$, degree $m+1$, $b_v=m$, $p_v=1$ and $\ell_v=0$. Call $v$ high if $d_v=n-1$ and low otherwise. Two vertices of $V$ in a $C$-pair have equal $f$-values, since $i$ contributes $t+u$ in either order and every other common neighbor contributes $u$. All remaining terms vanish by the twin property.

Suppose $W'\ne\varnothing$. Some $v\in V$ has $\ell_v>0$ by connectivity, so it is high. All vertices outside its class in $V$ form $C$-pairs with $v$, since $b_v=0$. Consequently $f$ is constant on $V$ and less than $A$, excluding low vertices. Choose $x\in W'$ with a neighbor $v\in V$. It has a nonneighbor $z\in V$, as $d_x<n$. The $C$-pair $zx$ gives
\[
 f_z-f_x=u,
\]
since $i$ contributes $u$ at $z$ and is absent at $x$, and every common neighbor contributes $u$ in both orders. Put $\Delta=d_v-d_x\ge0$. On the $B$-edge $vx$ we obtain
\begin{align*}
 f_v-f_x&=t(p_v-p_x+1)-B\Delta,\\
 f_v-f_x&=t(p_x-p_v)+u(1-\Delta).
\end{align*}
The first equality counts incident $A$-edges, including $vi$. For the second subtract the two $B$-rows in \eqref{rows}. The counts of neighboring $A$-partners of the other endpoint are $p_x-1$ and $p_v-1$. The counts of neighboring $C$-partners are $d_v-2-c_{vx}$ and $d_x-1-c_{vx}$, since $i$ has value $B$ to $x$. Adding now gives $2u=2(f_v-f_x)\le t+u$, impossible.

Finally, suppose $W'=\varnothing$. Each high class has size $n-1$ and no edges to other classes in $V$. If one exists, the other $m$ vertices cannot accommodate a second high class or a low vertex with $m$ neighbors in $V$. Thus all are low and $k=3$. At $i$ with any partner in $V$, the $m$ other $B$-neighbors of that partner in $V$ and its $m+1$ nonneighbors give
\[
 -2m(m-1)=f_i=A-tm-(t+u)(m+1)=-6(m+1).
\]
This would give $(m-2)^2=7$, impossible.
\end{proof}
\begin{lemma}\label{twins}
For $k\ge4$ there is no $A$-pair between two mixed vertices.
\end{lemma}
\begin{proof}
Suppose such a pair exists. Its endpoints are true twins of degree $n-1$. Take their entire true-twin class $T$ (vertices with the same closed neighborhood). Each member has the same resistances to vertices outside $T$, and all pairs within $T$ have value $A$. Let $Y,D$ be the common neighbors outside $T$ having value $A,B$, respectively, to $T$. There are no other external neighbors. Put
\[
 p=|T|,\quad h=|Y|,\quad b=|D|,\qquad p+h+b=n,\qquad f_T=A-tb ,
\]
where $f_T$ denotes $f_x$ for $x\in T$.

Every $y\in Y$ is $C$-free, since otherwise the $A$-pair to $T$ would make $y$ a member of $T$. The same degree argument gives $d_y\ge n$ and so $f_y\le0$. A $B$-pair in $Y$ would give $f_y\ge tp$ by \eqref{rows}, using the common neighbors in $T$. Thus every pair in $T\cup Y$ has value $A$. Applying the first line of \eqref{rows} at a vertex of $T$ with partner $y\in Y$ gives $A-tb=A-t|D\cap B_y|$, so all $Y$--$D$ pairs have value $B$. Fix $x\in T$ and $v\in C_x$. Each $y\in Y$ belongs to $N(x)$ and satisfies $W_{yv}\le B$ since $y$ is $C$-free. Each such $y$ therefore contributes at least $u$ in \eqref{local} at $(x,v)$. Hence
\begin{equation}\label{size}
 A-tb=f_T\ge uh,\qquad t(n-p)=t(b+h)\le tb+uh\le 2m.
\end{equation}

\smallskip
\noindent\emph{Case 1. $D\ne\varnothing$.}
By \eqref{size}, $p\ge n-2m/t$. For $z\in D$, apply the middle line of \eqref{rows} at a member of $T$ with partner $z$. The other members of $T$ and all of $Y$ contribute zero, whence
\begin{equation}\label{insideD}
 u|D\cap C_z|-t|D\cap A_z|=t(b+1).
\end{equation}
In particular $u(b-1)\ge t(b+1)$, so $b\ge k$ and $z$ has a $C$-partner in $D$. In the identity at $z$ with this partner, the $p$ neighbors in $T$ give $f_z\ge up$.

There is no $A$-nonedge from $T$ to a vertex $y$ outside it. Otherwise $f_T=0$ and all vertices of $D$ would have value $A$ to $y$. Every $C$-partner of $T$ would also have value $C$ to all of $D$, by the last line of \eqref{rows} at $T$. A vertex $z\in D$ would then have an $A$-partner and no $C$-edge, hence no neighbor among the $C$-partners of $T$. Applying \eqref{rows} at $z$ with partner in $T$ would give $f_z\ge B>A$, a contradiction.

If $z\in D$ had an $A$-partner $y$, then $y$ could lie neither in $T$ nor in $Y$. By the preceding paragraph every vertex of $T$ has value at least $B$ to $y$. Thus $up\le f_z\le A-tp$, or $p\le m/k$. This contradicts \eqref{size}, since $1-2/(k-1)>1/k$ for $k\ge4$. Hence $D$ consists of $A$-free vertices.

In fact $f_z>B$ throughout $D$. For $k\ge5$, \eqref{size} gives $p\ge m/2+k$, so $up>B$. If $k=4$, then $p\ge m/3+4$. An $A$-free $z\in D$ has $f_z\le 2mn-B(m+1)=3m-3$. More precisely, if $f_z\le B$, it has no $C$-edge and $f_z=2mn-Bd_z$. For $d_z\ge m+2$ this is at most $m-6<5p$. For $d_z=m+1$ it is $3m-3$, which exceeds $B$ if $m>6$ and is smaller than $5p$ if $m\le6$. Both alternatives contradict $5p\le f_z\le B$.

Consequently all pairs in $D$ have value $C$. Now \eqref{insideD} gives $u(b-1)=t(b+1)$, so $b=k$ and $p+h=m$. Since $z\in D$ is $A$-free, we obtain
\[
 B d_z\le mC-f_z\le mC-up=mB+uh\le mB+A<(m+1)B
\]
by \eqref{size}. This contradicts \eqref{mindeg}.

\smallskip
\noindent\emph{Case 2. $D=\varnothing$.}
Here $p+h=n$ and $f_T=A$. Put $F=V(G)\setminus(T\cup Y)$, so $|F|=m$. Each vertex $v\in F$ is a nonneighbor of $T$. Its pairs to $T$ cannot have value $A$ since $f_T>0$. If they had value $B$, the $B$-row at $T$ would give $A\le th$, whereas $A\ge uh$ by \eqref{size}. Hence $W_{xv}=C$ for all $x\in T$. The two orders of this pair give
\begin{equation}\label{isolatedclass}
 A=uh+t|Y\cap A_v|,\qquad f_v=(t+u)|N(v)\cap Y|.
\end{equation}
Write $g_v=|N(v)\cap Y|\ge2$, since $d_v\ge m+1$. Let $\alpha=|Y\cap A_v|$, independent of $v$.

If $\alpha=0$, every vertex $v\in F$ has a $B$-edge to a $C$-free vertex, so $f_v\ge B$ and $v$ is $A$-free. At such an edge \eqref{rows} gives $f_v=B+t(g_v-1)$. Thus $ug_v=A=uh$, so $g_v=h$ and $f_v>B$. Every pair within $F$ has value $C$. The definition of $f_v$ now gives
\[
 C(m-d_v)=th,
\]
impossible since $0<th<uh=A<C$.

If $\alpha>0$, every $v\in F$ is mixed. It has $f_v>0$, so all its $A$-partners are adjacent to it. No $B$-edge joins it to $Y$, since this would give $f_v\ge B$. Consequently $g_v=\alpha\ge2$. By \eqref{isolatedclass}, $2m\ge2(u+t)=4k$ and $h\le2m/u\le m/2$.

Take $y\in Y$ and $v\in F$ with $W_{yv}=A$. Every edge at $y$ has value $A$, by the preceding paragraph and the fact that $T\cup Y$ has only $A$-pairs. Write $\ell=|N(y)\cap F|$ and $s=|N(y)\cap Y|$. Comparing $f_y$ with partners in $T$ and with partner $v$, respectively, gives
\[
 A(n-d_y)=f_y=A-2k\ell\le A-2kp,
\]
since all $p$ vertices of $T$ are neighbors of $y$ with value $C$ to $v$. Hence $\ell\ge p$. Using $d_y=p+s+\ell$ yields
\[
 (m-k)p\le(m-k)\ell=m(h-1-s)\le m(h-1).
\]
On the other hand, $p=m+k-h$, $h\le m/2$ and $m\ge2k$ give
\[
 (m-k)p-m(h-1)=m^2-k^2-(2m-k)h+m
 \ge k(m/2-k)+m>0.
\]
This final contradiction excludes the class $T$.
\end{proof}
\section{The structure of the mixed vertices}\label{sec:remaining}

We continue under the counterexample assumption. We now have $k\ge4$, $\delta(G)\ge m+1$ and a nonempty set $M$ of
mixed vertices, with no $A$-pair inside $M$. Let $U$ consist of the
vertices with no $C$-partner, put $Z=V(G)\setminus U$, and let
$Q=Z\setminus M$. Thus every vertex of $Q$ has a $C$-partner and no
$A$-partner. For $x\in Z$ write
\[
 U_x=N(x)\cap U,\qquad T_x=N(x)\cap Z,\qquad a_x=|U_x|.
\]
Set
\[
 d=\left\lfloor\frac{2mn}{B}\right\rfloor,\qquad w=2mn-Bd.
\]

\begin{lemma}\label{uniform}
Every $x\in M$ has degree $d$, where $m+1\le d\le n-2$, and $w>0$.
Its $A$-partners are precisely the vertices of $U_x$, and
$f_x=w+t a_x$. Every pair in $U$ has value $A$.
\end{lemma}
\begin{proof}
An $A$-partner of $x\in M$ must lie in $U$. By \eqref{local}, an
$A$-partner gives $f_x\le A$, whereas a $C$-edge would give $f_x\ge C$.
A $B$-edge from $x$ to $y\in U$ would give $f_x\ge B$, since the
term at $y$ is $B$ and all other terms are nonnegative. Thus all
edges from $x$ to $U$ have type $A$, and those to $Z$ have type $B$.
Applying \eqref{local} to a $C$-partner of $x$ gives $f_x\ge u a_x$,
as each vertex of $U_x$ contributes at least $C-B=u$. Hence
\[
 0\le 2a_x\le f_x-t a_x=2mn-Bd_x\le A<B.
\]
This gives $d_x=d$ and $f_x=w+t a_x$. The lower bound on $d$ follows
from the minimum degree. The upper bound follows from
$B(n-1)-2mn=m(k-3)+(k-1)^2>0$.

If $w=0$, then $a_x=f_x=0$ for every $x\in M$. Choose $x\in M$ with
an $A$-partner $y$ and a $C$-partner $z$. The set
\[
 S=\{v: W_{vy}=A,\ W_{vz}=C\}
\]
contains $x$ and lies in $M$. For every $v\in S$, neither $y$ nor $z$
is a neighbor of $v$. In \eqref{local} at $v$ with partner $y$ all
summands are nonpositive, and with partner $z$ all are nonnegative.
Both sums vanish, so $N(v)\subseteq S$. This contradicts connectedness
because $y\notin S$. Thus $w>0$. Now $f_x>0$ rules out an $A$-nonedge
at $x$ by \eqref{local}.

Every $y\in U$ has an $A$-partner in $M$. Indeed, if it had none, then
for any $x\in M$ the pair $xy$ would be a $B$-nonedge. In
\eqref{local} at $x$ with partner $y$, only vertices of $U_x$ could
contribute positively, each by at most $t$. This would give
$f_x\le t a_x$, contradicting $f_x=w+t a_x$ and $w>0$. Choose an $A$-partner $x\in M$ of $y$. If $d_y\le n$, then $d_x+d_y+2\le 2n$.
By \eqref{deg} equality is necessary, forcing $x,y$ to be true
twins of equal degree. This is incompatible with $d_x\le n-2$.
Consequently $d_y\ge n+1$ and $f_y\le 2mn-A(n+1)<0$.
A $B$-partner in $U$ would give $f_y\ge0$ by \eqref{local}. Thus every pair in $U$ has value $A$.
\end{proof}

\begin{lemma}\label{remaining}
The number $a_x$ is constant on $M$, and $Q$ is empty.
\end{lemma}
\begin{proof}
Every vertex $z\in Q$ has $f_z\ge0$ and all incident edges have
scaled resistance at least $B$, so $d_z\le d$. Consequently every $B$-pair in
$Z$ is an edge. Otherwise \eqref{deg} would give
$B/(mn)\ge 2/d>B/(mn)$, since $w>0$.

Let $Q_0=\{z\in Q:f_z\le B\}$. A vertex $z\in Q_0$ has no $C$-edge,
so $f_z=2mn-Bd_z\in[0,B]$. Since $0<w<B$, it follows that $d_z=d$
and $f_z=w$. A neighbor in $U$ would give $f_z\ge B$, so $a_z=0$.
For each $x\in M\cup Q_0$ the $A$-partners are therefore exactly $U_x$,
and the $B$-partners in $Z$ are exactly $T_x$.

For distinct $x,y\in M\cup Q_0$ we claim that
\begin{equation}\label{last-common}
 f_x=u a_x+t|U_x\cap U_y|+u|T_x\cap T_y|+(C-ud)\eps_{xy}.
\end{equation}
To see this, first sum $C-W_{zy}$ over $z\in N(x)$. Every vertex in $U_x$ contributes $u$ and contributes a further $t$ if it belongs to $U_y$. Among the vertices in $T_x$, each member of $T_y$ contributes $u$, and $y$ itself contributes $C$ if $xy$ is an edge. All remaining terms vanish. To recover $f_x$ in \eqref{local}, subtract $ud$ exactly when $xy$ has value $B$, that is, exactly when $xy$ is an edge. Interchanging $x$ and $y$ in
\eqref{last-common} gives $f_x-u a_x=f_y-u a_y$. Since
$f_x-u a_x=w-2a_x$, all $a_x$ on $M\cup Q_0$ are equal.
They are positive on $M$, so $Q_0$ is empty. Write $a$ for their
common value on $M$.

Suppose $z\in Q$. We have $f_z>B$, so every other vertex in $Q$ is
a $C$-partner of $z$. In fact, a $B$-partner with no $A$-partner of
its own would give $f_z\le B$ by \eqref{local}. Put $g=|U_z|$.
If $x\in M$ is adjacent to $z$, then
\[
 B<f_z=B+t|U_z\cap U_x|
       -u|\{v\in N(z):W_{vx}=C\}|\le B+tg .
\]
In particular there is a vertex $y\in U_z\cap U_x$. Applying
\eqref{local} at $z$ with partner $y$ gives $f_z\ge B+tg$, because
$y$ contributes $B$, the other $g-1$ vertices of $U_z$ and $x$ each
contribute $t$, and the remaining terms are nonnegative.
Equality follows. Thus $U_z\subseteq U_x$ for every such $x$, and
a second neighbor of $z$ in $M$ would contribute another $t$ in the
same sum at $y$. Hence $z$ has at most one neighbor in $M$.

If $z$ has no neighbor in $M$, then $g>0$, since otherwise
$f_z=C(m-d_z)<0$. Taking any $y\in U_z$ in \eqref{local} gives
$f_z=B+t(g-1)$, as all pairs between $U$ and $Q$ have type $B$.
Thus in every case $f_z\le B+tg$. Any $C$-edge $zz'$ would have
$z'\in Q$ and would give $f_z\ge C+ug>B+tg$, by counting $z'$ and
$U_z$ in \eqref{local}. Thus $z$ has no $C$-edge. If $z$ has one neighbor in $M$, then $d_z=g+1$ and $f_z=B+tg$. If it has none, $d_z=g$ and $f_z=B+t(g-1)$. In both cases
\[
 mC-Bd_z=f_z=A+td_z.
\]
Since $B+t=2(n-1)$, we obtain $d_z=m$, contrary to \eqref{mindeg}.
\end{proof}

\section{A spectral criterion and the bipartite theorem}\label{blocksec}
We isolate a matrix criterion that applies without any restriction on the number of resistance values inside the second part. In this section $J$ may be rectangular and $\Pi_Y=I-J/|Y|$ denotes centering on $Y$.

\begin{lemma}\label{block}
Let $X,Y$ partition a connected graph into nonempty sets. Suppose every vertex in $X$ has total degree $d$ and $G[X]$ is regular of positive degree. Let $H$ be its adjacency matrix and $K$ the adjacency block from $X$ to $Y$. Suppose the scaled resistance matrix $W=\rho R$ satisfies
\[
 W_{XX}=c(J-I)-uH,\qquad W_{XY}=\beta J-tK,\qquad t,u>0,
\]
and $\lambda_{\max}(-\Pi_Y W_{YY}\Pi_Y)\le td$. Then every negative eigenvalue $\lambda$ of $H$ satisfies
\begin{equation}\label{quad}
 (d-\lambda)(c+u\lambda)=2\rho .
\end{equation}
In particular, if $c/u$ and $\rho/u$ are rational and $ud>c$, the inequalities
\begin{equation}\label{gap}
 (d+2)(c-2u)<2\rho<(d+1)(c-u)
\end{equation}
cannot both hold.
\end{lemma}
\begin{proof}
For $\lambda<0$ and $Hv=\lambda v$, we have $v^{\mathsf T}\one=0$ by regularity. As $K\one$ is constant, $z=K^{\mathsf T}v$ also has zero sum. If $G[X]$ has degree $r$, then $f_x=2\rho-r(c-u)-(d-r)(\beta-t)$ for every $x\in X$, so $v^{\mathsf T}f_X=0$. Multiply the $X$-rows of \eqref{LW} on the left by $v^{\mathsf T}$. Using the two column blocks, projecting the second onto $\one^\perp$, and transposing gives
\begin{align}
 tKK^{\mathsf T}v&=\big((d-\lambda)(c+u\lambda)-2\rho\big)v,\label{transfer1}\\
 -\Pi_Y W_{YY}\Pi_Y z&=t(d-\lambda)z.\label{transfer2}
\end{align}
The assumed spectral bound implies $z=0$ since $t(d-\lambda)>td$. This proves \eqref{quad}.

As $H$ is nonzero and has zero trace, it has a negative eigenvalue. Under \eqref{gap}, the monic quadratic $[2\rho-(d-x)(c+ux)]/u$ has a root $\xi$ strictly between $-2$ and $-1$. The sum of its roots is $d-c/u>0$, so the other root is positive. Hence $\xi$ is the only possible negative eigenvalue. It cannot be rational, since a rational eigenvalue of an integer matrix is an integer. The two roots of this rational quadratic must therefore occur with equal multiplicity in the characteristic polynomial of $H$. Their total contribution to the trace is positive, and all remaining eigenvalues are nonnegative. This contradicts $\tr H=0$.
\end{proof}

\begin{proof}[Proof of Theorem~\ref{main}]
By the preliminaries, it suffices to take $3\le m\le n-2$ and $n\le3m+1$. Assume that $G$ is a counterexample. Lemmas~\ref{lem:minimum-degree}, \ref{mixed} and~\ref{small} give $\delta(G)\ge m+1$, $M\ne\varnothing$ and $k\ge4$. Lemmas~\ref{twins}--\ref{remaining} give $V(G)=M\cup U$ with every vertex of $M$ of degree $d$ and with exactly $a$ neighbors in $U$. In particular $U$ is nonempty. Since $ua\le f_x\le A$ on $M$, we have $d-a>0$.

Apply Lemma~\ref{block} with $X=M$, $Y=U$, $\rho=mn$, $c=C$ and $\beta=B$. The block formulas follow from Lemmas~\ref{uniform} and~\ref{remaining} and the fact that a $B$-pair in $M$ is an edge. Since $W_{UU}=A(J-I)$, the centered spectral bound holds by $A<td$. Moreover
\[
 d-\frac C u\ge m+1-\frac{2n}{k+1}=\frac{(k-1)(m-1)}{k+1}>0.
\]
By $d\le n-2$ and $0<w=mC-Bd<B$ we have
\[
 (d+2)(C-2u)=2(d+2)(m-1)<2mn<(d+1)B=(d+1)(C-u).
\]
This contradicts Lemma~\ref{block}.
\end{proof}

\section*{Funding}
This work was supported by the Natural Science Foundation of Shandong Province (Grant No.~ZR2024MA073).

\section*{Data availability}
All arguments are contained in the article. No external datasets were used.

\end{document}